\documentclass[11pt,a4paper,reqno]{amsart}
\usepackage[T1]{fontenc}
\usepackage{lmodern,amsmath,amssymb,amsthm,microtype}
\usepackage[margin=28mm]{geometry}
\usepackage{xcolor}
\usepackage{tikz-cd}
\usepackage[
colorlinks=true,
linkcolor=red,
citecolor=blue!55!black,
urlcolor=blue!55!black,
pdftitle={...}
]{hyperref}
\hypersetup{pdftitle={Positivity of Tschirnhausen bundles on rational homogeneous spaces},
  pdfauthor={Rong Du and Xinyi Fang},
  pdfkeywords={finite morphisms, Tschirnhausen bundles, flag varieties, Hodge modules}}
\numberwithin{equation}{section}
\newtheorem{theorem}{Theorem}[section]
\newtheorem{proposition}[theorem]{Proposition}
\newtheorem{lemma}[theorem]{Lemma}
\newtheorem{remark}[theorem]{Remark}
\newtheorem{conjecture}[theorem]{Conjecture}
\newtheorem{corollary}[theorem]{Corollary}

\newcommand{\PP}{\mathbb P}
\newcommand{\OO}{\mathcal O}
\newcommand{\DD}{\mathcal D}

\newcommand{\frg}{\mathfrak g}

\title[Positivity of Tschirnhausen bundles]{Debarre's ampleness conjecture for rational homogeneous spaces}%Positivity of Tschirnhausen bundles\\on rational homogeneous spaces}
\author{Rong Du}
\address{School of Mathematical Sciences, Key Laboratory of MEA (Ministry of
Education) and Shanghai Key Laboratory of PMMP, East China Normal University,
Rm.~312, Math.~Bldg, 500 Dongchuan Road, Shanghai 200241, P.~R.~China}
\email{rdu@math.ecnu.edu.cn}
\author{Xinyi Fang}
\address{Department of Mathematics, Shanghai Normal University,
Shanghai 200234, P.~R.~China}
\email{xinyif@shnu.edu.cn}
\thanks{1. Rong Du was supported by the National Natural Science Foundation of
China (Grant No.~12471040) and the Science and Technology Commission of
Shanghai Municipality (Grant No.~22DZ2229014). 
2. Xinyi Fang was supported by
the National Natural Science Foundation of China (Grant Nos.~12501057 and
12471040).}
\begin{document}
\begin{abstract}
Let $f\colon X\to Y$ be a finite surjective morphism of degree
$d\geq 2$ from a smooth connected complex projective variety
onto a rational homogeneous space of dimension $n$.
We prove Debarre's ampleness conjecture for rational homogeneous
spaces of Picard number one. More precisely, we show that the
Tschirnhausen bundle $E_f$ twisted by the inverse of the ample
generator of $\operatorname{Pic}(Y)$ is globally generated.
As a consequence, the pullback
$f^*\colon H^r(Y,\mathbb C)\to H^r(X,\mathbb C)$
is an isomorphism for $r\leq n-d+1$, extending Lazarsfeld's
theorem for projective space to all generalized Grassmannians.
For rational homogeneous spaces of arbitrary Picard number,
we prove that $E_f$ is a quotient of a direct sum of fundamental
line bundles. This establishes the $k$-ampleness conjecture of
Kim and Manivel and yields a 
Barth-Lefschetz-Lazarsfeld type theorem.
\end{abstract}
\maketitle
	
\section{Introduction}\label{intro}
In this article, we assume all the varieties are defined over the complex number field $\mathbb{C}$. Let $f\colon X\to Y$ be a finite surjective morphism of degree $d\geq 2$
between smooth connected complex projective varieties of dimension $n$. We call such a morphism a cover. Since $f$ is flat, the normalized trace
gives a splitting
\begin{equation}\label{split}
	f_*\mathcal O_X\cong\mathcal O_Y\oplus E_f^\vee,
	\qquad E_f=(f_*\mathcal O_X/\mathcal O_Y)^\vee .
\end{equation}
The vector bundle $E_f$ of rank $d-1$ is called the
\emph{Tschirnhausen bundle} of $f$. 
When $Y=\mathbb P^n$, Lazarsfeld \cite{Laz} proved that $E_f(-1)$ is globally generated. In particular, $E_f$ is ample. As a consequence, he obtained a celebrated result: the induced morphism 
$f^*\colon H^i(Y,\mathbb C)\to H^i(X,\mathbb C)$ is an isomorphism
for $i\leq n-d+1$. 

The positivity of $E_f$ depends on the geometry of the base.
Peternell and Sommese \cite{PS1,PS2} studied this question for
covers of projective manifolds, particularly Fano manifolds.
For simple homogeneous spaces, Debarre \cite{Deb1}
formulated a conjecture concerning the ampleness of $E_f$.
He subsequently established the conjecture for simple
abelian varieties \cite{Deb2}, provided that
$f$ does not factor through any nontrivial isogeny onto $Y$.
Since rational homogeneous spaces are simply connected,
no such factorization through a nontrivial connected
finite \'etale cover is possible. In this setting,
Debarre's conjecture takes the following form
(see also \cite{KM}).

\medskip
\noindent\textbf{Conjecture (Debarre).}
\emph{Let $f\colon X\to Y$ be a cover of a rational homogeneous
	space $Y=G/P$ of Picard number one. Then $E_f$ is ample.}
\medskip

 For ordinary Grassmannians, Kim \cite{Kim1} proved that
 $E_f$ is globally generated and obtained a Barth--Lefschetz
 type theorem by estimating its $k$-ampleness.
 Manivel \cite{Man} subsequently proved the stronger result
 that $E_f(-1)$ is globally generated, thereby establishing
 Debarre's conjecture in this case. For smooth quadrics, Kim \cite{Kim2} established the global
 generation of $E_f$.
 Using Castelnuovo-Mumford type criteria involving tautological
and spinor bundles, Kim and Manivel \cite{KM} proved that
$E_f(-1)$ is globally generated for Lagrangian Grassmannians and
smooth quadrics of dimensions three through six. %More recently, for smooth quadrics of arbitrary dimension $n\geq 3$, the first author\cite[Theorem~1.1 and Corollary~1.2]{DuQ} proved that$E_f(-1)$ is globally generated whenever $d\leq n-1$or $d=n$ with $n$ odd.He also established the Barth--Lefschetz isomorphismin the full range predicted by Lazarsfeld's theorem,without any restriction on the degree of the cover.
These results represent significant progress towards
Debarre's conjecture and in several important cases,
establish a stronger positivity property than ampleness.
The proofs, however, rely heavily on the specific geometry
of the homogeneous spaces under consideration, making it
difficult to extend these methods to arbitrary rational
homogeneous spaces of Picard number one.

The Picard number assumption in Debarre's conjecture is essential.
For example,
pulling back a double cover of $\mathbb P^1$ branched at two points
along the first projection of $\mathbb P^1\times\mathbb P^1$ gives
$E_f\cong\mathcal O(1,0)$, which is trivial on the fibers of that
projection.
More generally, let $Y$ be a rational homogeneous space $G/P_I$, where $I$ is the set of marked nodes
of the Dynkin diagram of $G$. For $i\in I$, let
$p_i\colon Y\to G/P_i$ be the projection to the corresponding
maximal parabolic quotient, and denote by $L_{\lambda_i}$ the
pullback of its ample generator. A cover obtained by base change
along $p_i$ has trivial Tschirnhausen bundle on every fiber of $p_i$.
These observations led Kim and Manivel
\cite[Section~5.3]{KM} to conjecture that $E_f$ is
$k_Y$-ample in the sense of Sommese \cite{Som}, where
\[
k_Y=\max_{i\in I}\dim(P_i/P_I).
\]
When $Y$ has Picard number one, $k_Y=0$, so that
this conjecture reduces to Debarre's conjecture.
As a first step towards their conjecture, Kim and Manivel
\cite[Theorem~D]{KM} proved that $E_f$ is globally generated
for rational homogeneous spaces of types $A$ and $C$.
By Kim's generalization of Lazarsfeld's theorem
\cite[Theorem~(4.2)]{Kim1}, the conjecture would imply
a Barth-Lefschetz type theorem asserting that the
natural pullback $f^*\colon H^r(Y,\mathbb C)\longrightarrow H^r(X,\mathbb C)$
is an isomorphism for $r\leq n-d-k_Y+1$. In this paper, we settle both conjectures by a uniform
approach based on the theory of Hodge modules.
Our results strengthen the predicted positivity properties
of the Tschirnhausen bundle. We begin with the case of
Picard number one, where we extend Lazarsfeld's global
generation theorem to all generalized Grassmannians,
without any restriction on the degree of the cover.

\begin{theorem}\label{main}
	Let $f\colon X\to Y$ be a cover of a rational homogeneous space
	$Y=G/P$ of Picard number one.
	Then $E_f(-1)$ is globally generated and hence
	$E_f$ is ample.
\end{theorem}

Applying Lazarsfeld's theorem gives the following.

\begin{corollary}\label{cor:intro-barth}
	Under the hypotheses of Theorem~\ref{main}, the pullback map induces an isomorphism
	\[
	f^*\colon H^r(Y,\mathbb C)\xrightarrow{\sim}H^r(X,\mathbb C)
	\qquad (0\leq r\leq n-d+1).
	\]
\end{corollary}

For arbitrary $Y=G/P_I$, we prove that the natural evaluation map
\begin{equation}\label{basic}
	\bigoplus_{i\in I}H^0(Y,E_f\otimes L_{-\lambda_i})
	\otimes_{\mathbb C}L_{\lambda_i}\longrightarrow E_f
\end{equation}
is surjective (Theorem~\ref{thm:mixed-evaluation}). This gives
the $k_Y$-ampleness of $E_f$ and the Barth-Lefschetz-Lazarsfeld type theorem.\\

\noindent\textbf{Outline of the proof.}
The bundle $E_f$ need not be homogeneous. We pass to the full flag
variety $Z=G/B$ by forming the Cartesian square
\[
\begin{tikzcd}[column sep=4.5em,row sep=1.8em]
	\widehat X=X\times_Y Z
	\arrow[r,"\widehat\pi"] \arrow[d,"g"'] & X \arrow[d,"f"] \\
	Z=G/B \arrow[r,"\pi"'] & Y=G/P_I .
\end{tikzcd}
\]
The key observation is that the lowest Hodge piece of the direct
image of the constant Hodge module on $\widehat X$ satisfies
\begin{equation}\label{eq:intro-lowest}
	F_0(g_+\mathcal O_{\widehat X})
	\cong g_*\omega_{\widehat X/Z}
	\cong (g_*\mathcal O_{\widehat X})^\vee
	\cong\mathcal O_Z\oplus\pi^*E_f .
\end{equation}
By the semisimplicity of the category of polarizable pure
complex Hodge modules of fixed weight
\cite[Proposition~3.5]{PPS}, the direct image splits into
simple Hodge modules. Passing to the lowest Hodge pieces
and separating off the trivial summand, we obtain a
decomposition of $\pi^*E_f$ into vector bundles of the
form $A=F_0M$, where $M$ is a simple $\mathcal D_Z$-module.

A key ingredient of our proof is a criterion for the global
generation of twists of the lowest Hodge piece in terms of
its determinant (Proposition~\ref{positive}). The proof of this criterion combines a Casimir argument
with the filtered localization theorem of Davis and
Vilonen \cite[Theorem~5.3]{DV}.
Applying this criterion to each summand $A$, we find
an index $i\in I$ such that
$A\otimes\pi^*L_{-\lambda_i}$ is globally generated.
When $Y$ has Picard number one, the same twist works
for all summands, yielding the global generation of
$E_f(-1)$. For arbitrary Picard number, allowing the
twist to vary among the summands yields the surjectivity
of \eqref{basic}.\\

\noindent\textbf{Organization of the paper.}
In Section~2, we recall the basic facts of rational homogeneous spaces and the filtered localization theorem. In Section~3, we prove a determinant
criterion for global generation of the lowest Hodge piece.
In Section~4, we establish \eqref{eq:intro-lowest} and prove
Theorem~\ref{main}. In Section~5, we prove the conjecture of Kim and
Manivel and deduce the Barth-Lefschetz-Lazarsfeld type theorem.

\section{Preliminaries}\label{pre}
\subsection{Rational homogeneous spaces and marked Dynkin diagrams}

We will introduce some notations and briefly describe the basic facts about rational homogeneous spaces (for more details, see \cite{DFG, FLL, ott, snow}).\\

Let $G$ be a simply connected semi-simple linear algebraic group over the complex field $\mathbb{C}$. Denote $B\subset G$ (resp. $T\subset B$) a fixed Borel subgroup (resp. a maximal torus). We denote the Lie algebras of $G,~B,~T$ respectively by $\mathfrak{g},~\mathfrak{b},~\mathfrak{t}$. In fact, we will denote the Lie algebra of any closed subgroup of $G$ by the corresponding lower case Gothic character. Let $\Phi$ be the set of roots determined by $(\mathfrak{g},\mathfrak{t})$ , $\{\alpha_{1},\ldots,\alpha_{n}\}\subset \Phi$ a set of fixed simple roots and $\Phi^{+}$ the corresponding set of positive roots.

Let $\Delta:=\{1,2,\ldots,n\}$ be the index set of Dynkin nodes of $G$ and $I$ a subset of $\Delta$.
Let $\Phi^{-}_I$ be the set consisting of negative roots $\alpha$ with $\alpha=\sum_{i\notin I}a_{i}\alpha_{i}$ with $a_i \in \mathbb{Z}_{\le 0}$. Let
\begin{align}\label{para}
	\mathfrak{p}_{I}:=\mathfrak{t}{\huge \oplus}(\oplus_{\alpha\in\Phi^{+}}\mathfrak{g}_{\alpha})\oplus(\oplus_{\alpha\in\Phi^{-}_{I}}\mathfrak{g}_{\alpha})
\end{align}
and $P_{I}$ be the corresponding parabolic subgroup, where each $\mathfrak{g}_{\alpha}$ is a one-dimensional eigenspace with respect to the adjoint action of $\mathfrak{t}$. The quotient $G/P_I$ is called a {\it rational homogeneous space}. It is worth noting that when $I=\{k\}$, $P_k$ is a maximal parabolic subgroup of $G$.

As is well known, every rational homogeneous space $G/P$ can be decomposed into a product
\[G/P\cong G_1/P_{I_1}\times G_2/P_{I_2}\times \cdots \times G_m/P_{I_m}\]
of rational homogeneous spaces with simple algebraic groups $G_1, \cdots, G_m$. Each rational homogeneous space $G_i/P_{I_i}$, called the \emph{generalized flag manifold}. (We use the Bourbaki labeling for the Dynkin diagrams of simple Lie algebras as in \cite{FLL}.)

Every generalized flag manifold is classically determined by the marked Dynkin diagram (\cite{LM, MOSWW}). To be more specific, suppose that $X=G/P_I$ is a generalized flag manifold. Then $X$ can be represented by marking on the Dynkin diagram $\mathcal{D}(G)$ of $G$ the nodes corresponding to $I$. The two extremal cases correspond to the \emph{full flag varieties} $G/B$ (all nodes marked), and the \emph{generalized Grassmannians} $G/P_k$ (only one node marked). When it is necessary, we will make the type of the Dynkin diagram of $G$ explicit. For example, we denote by $A_n/P_I$ the variety $G/P_I$ where $\mathcal{D}(G)$ is of type $A_n$.

\subsection{Weights and Line bundles}
Let us first recall that the \emph{weight lattice} $\Lambda$ of $G$ is the set of all linear functions $\lambda: \mathfrak{t}\to \mathbb{C}$ for which $\frac{2(\lambda,\alpha)}{(\alpha,\alpha)}\in\mathbb{Z}$ for any $\alpha\in\Phi$, where $(,)$ denotes the Killing form. An element in $\Lambda$ is called a weight. A weight $\lambda\in\Lambda$ is said to be \emph{dominant} if $\frac{2(\lambda,\alpha)}{(\alpha,\alpha)}$ are non-negative for all simple roots $\alpha$. Let $\lambda_{1},\ldots,\lambda_{n}\in \Lambda$ be the {\it fundamental weights\/}, i.e., $\frac{2(\lambda_i,\alpha_j)}{(\alpha_j,\alpha_j)}=\delta_{ij}$ for simple roots $\alpha_{j}$. From this definition, $\lambda=\sum_{i=1}^{n}a_{i}\lambda_{i}$ is a dominant weight if and only if $a_{i}\geq 0$ for $1\leq i \leq n$.

By a classical result of Chevalley \cite[Expos\'e 15]{che},
$\operatorname{Pic}(G/B)=H^2(G/B,\mathbb{Z})=\Lambda$. More generally,
\[
\operatorname{Pic}(G/P_I)=H^2(G/P_I,\mathbb{Z})=\Lambda(I),
\]
where $\Lambda(I)$ is the sublattice of $\Lambda$ generated by the fundamental weights $\lambda_i$ dual to the simple roots $\alpha_i~(i\in I)$. %(or rather to the corresponding coroots).
 For each \(i\), let \(L_{\lambda_i}:=G\times^{P_i}\mathbb C_{-\lambda_i}\) be the ample generator of \(\operatorname{Pic}(G/P_i)\) associated with the fundamental weight \(\lambda_i\). By abuse of notation, we shall denote its pullbacks to \(G/P_I\) and \(G/B\) under the natural projections by the same symbol \(L_{\lambda_i}\). More generally, we use the same notation for a homogeneous line bundle and its pullbacks under natural projections between rational homogeneous spaces whenever no confusion arises.
 Hence $\{L_{\lambda_i}\}_{i\in I}$ is a basis of $\operatorname{Pic}(G/P_I)$, and consequently
\[
\rho(G/P_I)=|I|,
\]
where $|I|$ denotes the cardinality of $I$.

\subsection{Integral twists and global generation of the lowest Hodge piece}

We retain the notation of \S2.1, \S2.2. Denote by $Z=G/B$ the full flag variety. Let $\rho:=\lambda_{1}+\cdots+\lambda_{n}$ be the sum of the fundamental weights. For a weight $\eta$, let $L_\eta$ be the associated homogeneous line bundle. We work with left differential modules and increasing filtrations.

Let $\DD_Z$ be the sheaf of algebraic differential operators on $Z$. For a line bundle $L$ on $Z$, denote by $\DD(L)$ the sheaf of differential operators acting on local sections of $L$ (see \cite[Section 11]{HTT}). A local frame of $L$ identifies $\DD(L)$ with $\DD_Z$ on its domain. A change of frame conjugates the operators by the transition function. These local identifications give an equivalence of categories of left modules
\[
\operatorname{Mod}(\DD_Z)\xrightarrow{\ \sim\ }\operatorname{Mod}(\DD(L)),
\qquad M\longmapsto M\otimes_{\OO_Z}L .
\]
The inverse is given by tensoring with $L^{-1}$. In particular, this equivalence preserves simplicity.
We adopt the shifted convention of \cite[Section 5.1]{DV}, with the appropriate sign changes, since our Borel
subalgebra corresponds to the positive roots whereas
theirs corresponds to the negative roots. We write
\[
\DD_{\rho+\eta}:=\DD(L_\eta),\qquad M(\eta):=M\otimes_{\OO_Z}L_\eta .
\]
Thus $\DD_\rho=\DD_Z$ and the integral twist $M(\eta)$ of a left $\DD_Z$-module $M$ is naturally a left $\DD_{\rho+\eta}$-module.\\ %For background on twisted differential modules, see [7, \DVa{8}{\S\S2.1--2.2}].

 Let $(M,F_\bullet M)$ be the filtered left $\DD_Z$-module underlying a complex Hodge module on $Z$ (see \cite{Sai1, Sai2} for the general theory of Hodge module).
Integral twisting is compatible with the Hodge filtration (see \cite[Section~2.2]{DV}). More precisely, $M(\eta)$ underlies a twisted complex Hodge module, and its Hodge filtration is given by
\begin{equation}\label{eq:twistfiltration}
	F_p\bigl(M(\eta)\bigr)=(F_pM)\otimes_{\OO_Z}L_\eta,
	\quad(p\in\mathbb Z).
\end{equation}
%Indeed, integral twisting amounts to modifying the weak torus action by the character $\eta$ (see \cite{DV1, DV}). This preserves the Hodge filtration and, upon descent, tensors each filtration step with $L_\eta$ without shifting its index 

The following consequence of filtered localization reduces global generation of the lowest Hodge piece to the existence of a nonzero section of the underlying twisted differential module.

\begin{lemma}\label{generation}
	Let $(M,F_\bullet M)$ be the underlying filtered left $\mathcal{D}_Z$-module of a complex Hodge module on $Z$. Assume that $M$ is simple as a left $\mathcal{D}_Z$-module and $F_{-1}M=0$. For any weight $\eta$ such that $\rho+\eta$ is dominant, if
\[
H^0(Z,M\otimes_{\OO_Z}L_\eta)\ne0,
\]
	then $(F_0M)\otimes_{\OO_Z} L_\eta$ is globally generated as an $\OO_Z$-module.
\end{lemma}

\begin{proof}
	Set $N:=M\otimes_{\OO_Z}L_\eta$. Since $M$ is simple, $N$ is a simple left $\DD_{\rho+\eta}$-module. Choose a nonzero section $s\in H^0(Z,N)$. The submodule $\mathcal{D}_{\rho+\eta}\cdot s$ is nonzero, hence equals $N$ by simplicity. Thus $N$ is generated by its global sections as a left $\mathcal{D}_{\rho+\eta}$-module.
	
Since $(M,F_\bullet M)$ underlies a complex Hodge module, so does $(N,F_\bullet N)$, with $F_\bullet N$ given by \eqref{eq:twistfiltration}. As $\rho+\eta$ is dominant and $N$ is generated by its global sections as a left $\mathcal{D}_{\rho+\eta}$-module. Let $\widetilde{\DD}$ denote the extended sheaf of differential
operators on $Z$ (see \cite[Sections 2.2 and 5.1]{DV}).
Since $\DD_{\rho+\eta}$ is a quotient of $\widetilde{\DD}$,
$N$ is also generated by its global sections as a
$\widetilde{\DD}$-module. Then 
it follows from \cite[Theorem~5.3]{DV} that $F_\bullet N$ is generated by global sections. In filtration degree $0$, this gives
	\[
	F_0N=\sum_{a+b\leq 0} F_a\widetilde{\DD}\cdot H^0(Z,F_bN),
	\]
	where $F_a\widetilde{\DD}$ consists of operators of order at most $a$. In particular,
	$F_a\widetilde{\DD}=0$ for $a<0$ and
	$F_0\widetilde{\DD}=\mathcal O_Z$.
	 Since the Hodge filtration is increasing and $F_{-1}M=0$, \eqref{eq:twistfiltration} gives $F_bN=0$ for $b<0$. Thus the only remaining possibility in the above equality is the trivial case 
	 $a=b=0$. So $F_0N=\OO_Z\cdot H^0(Z,F_0N)$. Thus $F_0N$ is globally generated.
	%Equivalently, the evaluation map$H^0(Z,F_0N)\otimes_{\CC}\OO_Z\longrightarrow F_0N$is surjective. 
	By \eqref{eq:twistfiltration}, we have $F_0N=(F_0M)\otimes_{\OO_Z} L_\eta$, which gives the desired assertion.
\end{proof}

\section{Positivity of a lowest Hodge piece}

We retain the notation of Section \ref{pre} and set $Z=G/B$. Let $U(\mathfrak g)$ denote the universal enveloping algebra
of $\mathfrak g$ and $Z(U(\mathfrak g))$ be the center of $U(\mathfrak g)$. Recall that $(,)$ denotes the Killing form of $\mathfrak g$ and denote $|\eta|^2=(\eta,\eta)$. For an orthonormal basis $(a_k)$
of $\mathfrak g$ with respect to $(,)$, the
\emph{quadratic Casimir element} associated with the
Killing form is defined by
\[
C:=\sum_k a_k^2\in U(\mathfrak g).
\]
It is independent of the choice of basis and belongs to
$Z(U(\mathfrak g))$
(see \cite[Section 22]{Hum}).

Choose an orthonormal basis $(x_j)$ of $\mathfrak{t}$ and root vectors
$e_{\pm\alpha}\in\mathfrak g_{\pm\alpha}$ with
$(e_\alpha,e_{-\alpha})=1$. Since $[e_\alpha,e_{-\alpha}]=h_\alpha$,
we have
\begin{equation}\label{eq:casimir-expansion}
	\begin{aligned}
		C&=\sum_j x_j^2+\sum_{\alpha\in \Phi^+}
		(e_{-\alpha}e_\alpha+e_\alpha e_{-\alpha})\\
		&=\sum_j x_j^2+2\sum_{\alpha\in\Phi^+}e_\alpha e_{-\alpha}
		-\sum_{\alpha\in \Phi^+}h_\alpha .
	\end{aligned}
\end{equation}

Our interest in the Casimir element stems from its
action on twisted differential modules.
The dependence of its eigenvalue on the twisting
parameter will allow us to construct a right inverse
to an evaluation map and thereby establish the lifting
of global sections in Proposition~\ref{lifting}.
\begin{lemma}\label{lem:casimir}
	For any weight $\lambda$, the Casimir element $C$ acts on every
	left $\mathcal D_\lambda$-module $N$ 
	by the scalar $|\lambda|^2-|\rho|^2$.
\end{lemma}
	\begin{proof}
		Let $\tau=\lambda-\rho$. Then
		$\mathcal D_\lambda=\mathcal D(L_\tau)$. Differentiating the natural $G$-linearization of $L_\tau$
		induces an algebra homomorphism (see \cite[Eq.~(4.6)]{SV})
		\[
		\Phi_\lambda\colon U(\mathfrak g)
		\longrightarrow H^0(Z,\mathcal D_\lambda).
		\]
		We first establish the identity
		\begin{equation}\label{eq:casimir-identity}
			\Phi_\lambda(C)
			=\bigl(|\lambda|^2-|\rho|^2\bigr)
			1_{\mathcal D_\lambda}.
		\end{equation}
		
		Let $o=eB\in Z$ be the base point and let $s$ be
		a local section of $L_\tau$ near $o$.
		Recall that the natural action of $G$ on local
		sections is given by
		$(g\cdot s)(z)=g\cdot s(g^{-1}z)$.
		Differentiating this action at the identity yields
		\[
		(xs)(z)
		=
		\left.\frac{d}{dt}\right|_{t=0}
		\exp(tx)\cdot s(\exp(-tx)z),
		\qquad x\in\mathfrak g.
		\]
		In particular, since $B$ fixes $o$, for every
		$x\in\mathfrak b$ we have
		\begin{equation}\label{eq:fiber-action}
			(xs)(o)
			=
			\left.\frac{d}{dt}\right|_{t=0}
			\exp(tx)\cdot s(o)
			=x\cdot s(o).
		\end{equation}
		By the definition of the homogeneous line bundle
		$L_\tau=G\times^B\mathbb C_{-\tau}$, its fiber
		$(L_\tau)_o$ is a one-dimensional $\mathfrak b$-module
		of weight $-\tau$.
		Thus $\mathfrak{t}$ acts on $(L_\tau)_o$ through
		the weight $-\tau$, while the derived subalgebra
		\[
		[\mathfrak b,\mathfrak b]
		=
		\bigoplus_{\alpha\in\Phi^+}\mathfrak g_\alpha
		\]
		acts trivially, as it does on every one-dimensional
		$\mathfrak b$-module.
		It follows from \eqref{eq:fiber-action} that
		\begin{equation}\label{eq:base-point-action}
			\begin{aligned}
				(hs)(o)&=h\cdot s(o)=-\tau(h)s(o),
				\qquad h\in\mathfrak{t},\\
				(e_\alpha s)(o)&=e_\alpha\cdot s(o)=0,
				\qquad \alpha\in\Phi^+.
			\end{aligned}
		\end{equation}
		
		Applying the two identities in
		\eqref{eq:base-point-action} to the local sections
		$x_js$ and $e_{-\alpha}s$, respectively, gives
		\[
		(x_j^2s)(o)=\tau(x_j)^2s(o),
		\qquad
		(e_{\alpha} e_{-\alpha}s)(o)=0.
		\]
		Evaluating \eqref{eq:casimir-expansion} at $o$,
		we therefore obtain
		\[
		\begin{aligned}
			(Cs)(o)
			&=\left(
			\sum_j\tau(x_j)^2+
			\sum_{\alpha\in\Phi^+}\tau(h_\alpha)
			\right)s(o)\\
			&=\bigl(|\tau|^2+2(\tau,\rho)\bigr)s(o)\\
			&=\bigl(|\lambda|^2-|\rho|^2\bigr)s(o),
		\end{aligned}
		\]
		where the second equality follows from
		$\tau(h_\alpha)=(\tau,\alpha)$ and
		$\rho=\frac12\sum_{\alpha\in\Phi^+}\alpha$.\\
		
		Since $C$ is invariant under the adjoint action
		of $G$ and $G$ acts transitively on $Z$,
		the same identity holds at every point of $Z$.
		As $s$ was an arbitrary local section, this proves
		\eqref{eq:casimir-identity}.
		Finally, for every local section $v$ of an arbitrary
		left $\mathcal D_\lambda$-module $N$, we have
		\[
		C\cdot v
		=\Phi_\lambda(C)\cdot v
		=\bigl(|\lambda|^2-|\rho|^2\bigr)v,
		\]
		as desired.
\end{proof}

\begin{proposition}\label{lifting}
Let $\lambda$ be dominant, $N$ be a left $\DD_\lambda$-module,
and $\mu=m\lambda$ with $m\ge1$. Put
$V_\mu=H^0(Z,L_\mu)$. The multiplication map
\begin{equation*}
 H^0(Z,N)\otimes_{\mathbb C} V_\mu
       \longrightarrow H^0(Z,N\otimes L_\mu)
\end{equation*}
is surjective.
\end{proposition}
\begin{proof}
	%If $\lambda=0$, then $L_\mu=\mathcal O_Z$ and the assertion follows immediately. Assume $\lambda\ne0$. 
	Since $\mu$ is dominant, $L_\mu$ is globally generated.
	Let $K$ be the kernel of the evaluation map. We have a $G$-equivariant exact sequence
	\begin{equation}\label{eq:eval-original}
		0\longrightarrow K\longrightarrow V_\mu\otimes_{\mathbb C}\mathcal O_Z
		\xrightarrow{\mathrm{ev}}L_\mu\longrightarrow0 .
	\end{equation}
	The $G$-equivariance of $\mathrm{ev}$ makes $K$ a homogeneous
	vector bundle. Hence 
	$K$ is filtered by irreducible homogeneous bundles on $Z$. As $Z$ is the full flag variety $G/B$, irreducible homogeneous bundles on $Z$ are necessarily line bundles, and $K$
	 therefore admits the following homogeneous bundles filtration:
	 \begin{align}\label{homo filtration}
	  0=K_0\subset K_1\subset\cdots\subset K_r=K,\qquad
	 K_j/K_{j-1}\cong L_{\nu_j}~ (\nu_j\neq \mu).
	 \end{align}

	Tensoring \eqref{eq:eval-original} with $N$, we obtain the exact sequence of $\mathcal O_Z$-modules
	\begin{equation*}
		0\longrightarrow N\otimes K\longrightarrow N\otimes_{\mathbb C}V_\mu
		\xrightarrow{q}N\otimes L_\mu\longrightarrow0.
	\end{equation*}
For a homogeneous bundle $D$ on $Z$, the action of $x\in\mathfrak g$
	on $N\otimes D$ is given on local sections by
	$x(s\otimes v)=(xs)\otimes v+s\otimes(xv)$.
	This action on
	$N\otimes L_\nu$ is the one induced by its natural
	$\mathcal D_{\lambda+\nu}$-module structure for any weight
	$\nu$. The $G$-equivariance of $\mathrm{ev}$ and of the filtration
	\eqref{homo filtration} implies that $q$ is
	$\mathfrak g$-equivariant and that each $N\otimes K_j$ is
	$\mathfrak g$-stable. Hence we have
	$\mathfrak g$-equivariant isomorphisms
	\begin{equation}\label{eq:kernel-quotients}
		(N\otimes K_j)/(N\otimes K_{j-1})
		\cong N\otimes L_{\nu_j}.
	\end{equation}
	
	By Lemma~\ref{lem:casimir}, the operator
	\begin{equation*}
		A=C-\bigl(|\lambda+\mu|^2-|\rho|^2\bigr)\operatorname{id}
	\end{equation*}
	vanishes on $N\otimes L_\mu$ and acts on the $j$-th quotient in
	\eqref{eq:kernel-quotients} by the scalar
	$|\lambda+\nu_j|^2-|\lambda+\mu|^2$.
	This scalar is nonzero. Indeed, the weights of $V_\mu$ lie in the
	convex hull of the Weyl group orbit of $\mu$, so $|\nu_j|\leq|\mu|$.
	Since $\mu=m\lambda$ and $\nu_j\ne\mu$, we obtain
	\[
	|\lambda+\mu|^2-|\lambda+\nu_j|^2
	=\frac{m+1}{m}\bigl(|\mu|^2-|\nu_j|^2\bigr)
	+\frac{1}{m}|\mu-\nu_j|^2>0.
	\]
	
	%We now work in the category of sheaves of $\mathbb C$-vector spaces.
	Since $A$ is invertible on each successive quotient, repeated
	application of the short five lemma shows that $A$ restricts to an
	automorphism of $N\otimes K$.
	Applying the snake lemma to the commutative diagram with exact rows
	\[
	\begin{array}{ccccccccc}
		0&\longrightarrow&N\otimes K
		&\longrightarrow&N\otimes_{\mathbb C}V_\mu
		&\xrightarrow{q}&N\otimes L_\mu&\longrightarrow&0\\
		&&\big\downarrow{\scriptstyle A|_{N\otimes K}}
		&&\big\downarrow{\scriptstyle A}
		&&\big\downarrow{\scriptstyle 0}\\
		0&\longrightarrow&N\otimes K
		&\longrightarrow&N\otimes_{\mathbb C}V_\mu
		&\xrightarrow{q}&N\otimes L_\mu&\longrightarrow&0
	\end{array}
	\]
	gives an isomorphism
	\[
	q|_{\ker A}\colon\ker A\xrightarrow{\sim}N\otimes L_\mu.
	\]
	Thus $H^0(Z,\ker A)\cong H^0(Z,N\otimes L_\mu)$. Since 
	$H^0(Z,\ker A)\subseteq H^0(Z,N\otimes_{\mathbb C}V_\mu)
	\cong H^0(Z,N)\otimes_{\mathbb C}V_\mu$,
	the assertion follows.
\end{proof}

We now apply Proposition~\ref{lifting} to establish
a criterion for the global generation of the lowest Hodge
piece after twisting by the inverse of a fundamental line
bundle. The criterion depends only on the determinant of
the lowest Hodge piece.

\begin{proposition}\label{positive}
Let $(M,F_\bullet M)$ be the filtered left $\mathcal D_Z$-module underlying
a complex Hodge module on $Z$. Assume that $M$ is simple as a
$\mathcal D_Z$-module, $F_{-1}M=0$, and $A=F_0M$ is a vector bundle of positive rank. Then $A$ is globally generated. Moreover, write
\[
\det A\cong L_{\sum_{i\in\Delta}a_i\lambda_i},
\]
the vector bundle $A\otimes L_{-\lambda_i}$ is globally
generated for every $i\in\Delta$ with $a_i>0$.
\end{proposition}
\begin{proof}
Since $L_\rho$ is ample, $A\otimes L_{m\rho}$ has a nonzero
section for $m\gg 0$, and so does $M\otimes L_{m\rho}$. Note that  $\DD_Z=\DD_\rho$, Proposition \ref{lifting} implies that $H^0(Z,M)\ne0$. Applying Lemma \ref{generation} to $M$, we immediately conclude that $A=F_0M$ is globally generated.
 
 Fix $i\in\Delta$ such that $a_i>0$ and consider the
 natural projection
 \[
 q_i\colon Z=G/B\longrightarrow
 Z_i=G/P_{\Delta\setminus\{i\}}.
 \]
 Set
 \[
 \lambda=\rho-\lambda_i,\qquad
 N=M\otimes L_{-\lambda_i},\qquad
 A'=A\otimes L_{-\lambda_i}=F_0N.
 \]
 Since $\lambda$ is dominant, by Lemma \ref{generation} it suffices to show that $H^0(Z,N)\ne0$.
 
  Let $F$ be any fiber
 of $q_i$. Recall that $F\cong\mathbb P^1$ and
 \[
 L_{\lambda_j}|_F
 \cong\mathcal O_{\mathbb P^1}(\delta_{ij}).
 \]
 It follows from the Riemann--Roch theorem that
 \[
 \chi(F,A'|_F)
 	=\operatorname{rk}A'+\deg(\det A'|_F)
 	=\deg(\det A|_F)
 	=a_i>0.
 \]
 In particular, $H^0(F,A'|_F)\ne0$. By the base-change theorem, 
 the coherent sheaf $\mathcal E=(q_i)_*A'$
 has positive generic rank. On the other hand, $(q_i)_*L_{\lambda}=\sum_{j\ne i}\lambda_j$ is a very ample line bundle on $Z_i$. Thus by Serre's theorem, $\mathcal E\otimes (q_i)_*L_{m\lambda}$ is globally generated
 for $m\gg0$, which yields that 
 \[
 0\ne H^0(Z_i,\mathcal E\otimes (q_i)_*L_{m\lambda})
 \cong H^0(Z,A'\otimes L_{m\lambda}).
 \]
 As $A'\subseteq N$, 
$H^0(Z,N\otimes L_{m\lambda})\ne0$. Since $\lambda$ is dominant and $N$ is a left $\mathcal D_\lambda$-module, Proposition \ref{lifting} implies that $H^0(Z,N)\ne0$. This completes the proof.
\end{proof}

\section{Proof of the main theorem}
Let $f\colon X\to G/P_I$ be a finite cover of degree $d$ and 
write $E=E_f$, where $E_f$ is the Tschirnhausen bundle.
Base change along the natural projection $\pi\colon Z=G/B\to G/P_I$
yields the Cartesian diagram
\[
\begin{tikzcd}[column sep=3.6em,row sep=1.5em]
	\widehat X:=X\times_{G/P_I}Z \arrow[r,"\widehat\pi"] \arrow[d,"g"'] & X \arrow[d,"f"]\\
	Z \arrow[r,"\pi"'] & G/P_I .
\end{tikzcd}
\]
As with $\pi$, the morphism $\widehat\pi$ is smooth and projective with connected
fibers. Consequently, $\widehat X$ is smooth, connected and projective. In addition, $g$
is finite and flat of degree $d$. The flat base change and the trace maps then give
\begin{equation}\label{trace decomp}
	g_*\mathcal O_{\widehat X}\cong\pi^* f_*\mathcal O_X
	\cong\mathcal O_Z\oplus\pi^*E^\vee .
\end{equation}

\subsection{Decomposition of the pullback of the Tschirnhausen bundle}
\iffalse
Since $g$ is finite, the direct image of a coherent left
$\mathcal D_{\widehat X}$-module $M$ is given by
\[
g_+M=g_*\bigl(\mathcal D_{Z\leftarrow\widehat X}
\otimes_{\mathcal D_{\widehat X}}M\bigr),
\]
where $\mathcal D_{Z\leftarrow\widehat X}$ is the transfer bimodule for $g$.
The functor $g_+$ is exact \cite[Section 2.4, Remark~2.8 and Proposition~2.10]{kal}.

Consider the constant polarizable pure complex Hodge
module on $\widehat X$ with underlying left
$\mathcal D_{\widehat X}$-module $\mathcal O_{\widehat X}$.
By \cite[Theorem~3.7]{PPS},
its zeroth direct image under $g$ is a polarizable
pure complex Hodge module on $Z$ with underlying
left $\mathcal D_Z$-module
\[
\mathcal H:=g_+\mathcal O_{\widehat X}.
\]
We denote its Hodge filtration by $F_\bullet\mathcal H$.
\fi

In this section, we aim to decompose $\pi^*E$ into vector bundles
to which Proposition~\ref{positive} applies. We do this
by studying the lowest Hodge piece of the direct image
of the constant Hodge module on $\widehat X$.

Recall that the direct image of a left
$\mathcal D_{\widehat X}$-module $M$ under $g$
is defined by
\[
g_+M:=Rg_*\bigl(
\mathcal D_{Z\leftarrow\widehat X}
\otimes^{\mathbf L}_{\mathcal D_{\widehat X}}M
\bigr),
\]
where $\mathcal D_{Z\leftarrow\widehat X}$ is the
transfer bimodule associated with $g$
(see \cite[Definition~1.3.3 and Section~1.5]{HTT}).

Under the Riemann--Hilbert correspondence
\cite[Theorems~7.2.2 and~7.2.5]{HTT}, the left
$\mathcal D_{\widehat X}$-module $\mathcal O_{\widehat X}$
corresponds to the shifted constant sheaf
$\mathbb C_{\widehat X}[\dim\widehat X]$.
By compatibility with proper direct images
\cite[Theorem~7.1.1]{HTT}, $g_+\mathcal O_{\widehat X}$
therefore corresponds to
$Rg_*\mathbb C_{\widehat X}[\dim Z]$,
since $\dim\widehat X=\dim Z$.
As $g$ is finite and $\widehat X$ is smooth,
this complex is perverse
\cite[Proposition~8.2.30(i)]{HTT}.
Thus $g_+\mathcal O_{\widehat X}$ is concentrated
in degree zero. We denote the resulting left
$\mathcal D_Z$-module by
\[
\mathcal H:=g_+\mathcal O_{\widehat X}.
\]

Since $g$ is projective, Saito's direct image theorem
for complex Hodge modules \cite[Theorem~3.7]{PPS}
shows that the zeroth direct image of the constant
Hodge module on $\widehat X$ is a polarizable pure
complex Hodge module on $Z$ with underlying left
$\mathcal D_Z$-module $\mathcal H$.
We denote its Hodge filtration by $F_\bullet\mathcal H$.

\begin{lemma}\label{lem:cover-hodge}
	\textup{(i)} The module $\mathcal H$ has strict support $Z$, and
	\begin{equation}\label{lowest piece}
		F_{-1}\mathcal H=0,\qquad F_0\mathcal H\cong g_*\omega_{\widehat X/Z},
	\end{equation}
	where $\omega_{\widehat X/Z}:=\omega_{\widehat X}\otimes g^*\omega_Z^{-1}$.
	
	\textup{(ii)} There is a decomposition of filtered left $\mathcal D_Z$-modules
	\begin{equation}\label{eq:filtered-cover}
		(\mathcal H,F_\bullet\mathcal H)\cong
		\bigoplus_{a=0}^{t}(M_a,F_\bullet M_a).
	\end{equation}
	Each $M_a$ is a simple left $\mathcal D_Z$-module with support $Z$, and
	each $(M_a,F_\bullet M_a)$ underlies a polarizable pure complex Hodge module.
	Moreover, $M_0\cong\mathcal O_Z$ as a left $\mathcal D_Z$-module.
\end{lemma}

\begin{proof} 
	\iffalse
	Since $\widehat X$ is smooth and connected, $\mathcal O_{\widehat X}$ is
	a simple holonomic left $\mathcal D_{\widehat X}$-module. By
	\cite[Corollary~3.22]{kallstrom-finite}, every simple constituent of
	$\mathcal H$ has support $g(\widehat X)=Z$. Thus $\mathcal H$ has no nonzero
	submodule or quotient supported on a proper closed subset of $Z$. In other words, $\mathcal H$ has strict support $Z$. 
	\fi
	
	(i) Since all fibers of $g$ are zero-dimensional,
	\cite[Proposition~8.2.30(ii)]{HTT} implies that
	$Rg_*\mathbb C_{\widehat X}[\dim Z]$ has no nonzero
	subobject or quotient supported on a proper closed
	subset of $Z$. Hence $\mathcal H$ has strict support $Z$.
	
	Since $g$ is finite and surjective, we have
	$\dim\widehat X=\dim Z$. Applying
	\cite[Corollary~10.6]{PS} to $\mathcal H$, we obtain 
	\[
	\operatorname{gr}^F_p\mathcal H=0\quad(p<0),\qquad
	\operatorname{gr}^F_0\mathcal H\cong g_*\omega_{\widehat X/Z},
	\]
	where $\operatorname{gr}^F_p\mathcal H=F_p\mathcal H/F_{p-1}\mathcal H$.
	Since the filtration is bounded below, it follows that
	$F_{-1}\mathcal H=0$ and 
	$F_0\mathcal H\cong g_*\omega_{\widehat X/Z}$
	as asserted in \eqref{lowest piece}.
	
	(ii) By \cite[Proposition~3.5]{PPS}, the category of polarizable pure complex Hodge modules of fixed weight is semisimple. Decomposing the above zeroth direct image Hodge module into a direct sum of simple objects and then passing to the underlying filtered modules gives \eqref{eq:filtered-cover}.
 In particular, for every $p\in\mathbb Z$, we have
	\begin{equation}\label{summands}
		F_p\mathcal H\cong\bigoplus_{a=0}^t F_pM_a .
	\end{equation}
	Since $Z$ is smooth and projective, the complex perverse sheaf underlying
	each of these simple objects is simple by \cite[Proposition~3.8(a)]{PPS}.
	By the Riemann--Hilbert correspondence,
	each $M_a$ is therefore a simple left $\mathcal D_Z$-module. Its support is $Z$ by (i).
	
	Finally, the adjunction morphism
	\[
	\mathbb C_Z[\dim Z]\longrightarrow
	Rg_*\mathbb C_{\widehat X}[\dim Z]
	\]
	is nonzero, since it corresponds to the identity
	morphism of $\mathbb C_{\widehat X}[\dim Z]$
	under adjunction.
	By the Riemann--Hilbert correspondence, we obtain
	a nonzero morphism of left $\mathcal D_Z$-modules
	$\mathcal O_Z\to\mathcal H$.
	Its composite with the projection onto some $M_a$
	is nonzero and hence an isomorphism, since both
	$\mathcal O_Z$ and $M_a$ are simple.
	Relabeling the summands gives
	$M_0\cong\mathcal O_Z$.
\end{proof}

\begin{proposition}\label{prop:cover-decomposition}
	For $0\leq a\leq t$, let $A_a:=F_0M_a$ in \eqref{eq:filtered-cover}. Then $A_0\cong\mathcal O_Z$ and
	\begin{equation}\label{decomposition}
		\pi^*E\cong\bigoplus_{a=1}^t A_a .
	\end{equation}
	Moreover, for every $1\leq a\leq t$, the following hold.
	\begin{enumerate}
	\item[(1)] $F_{-1}M_a=0$.
		\item[(2)] $A_a$ is a vector bundle of positive rank.
		\item[(3)] $H^0(Z,A_a^\vee)=0$.
	\end{enumerate}
\end{proposition}

\begin{proof}
(1) Taking $p=-1$ in \eqref{summands}, we obtain
	$0=F_{-1}\mathcal H\cong\bigoplus_{a=0}^t F_{-1}M_a$. Hence
	$F_{-1}M_a=0$ for $0\leq a\leq t$. Next, taking 
	$p=0$ gives
\begin{equation}\label{degree zero}
		F_0\mathcal H\cong\bigoplus_{a=0}^t A_a .
	\end{equation}
	Thus every $A_a$ is locally free, for it is a direct summand of the vector
	bundle $F_0\mathcal H$.
	
	(2) Let $U\subseteq Z$ be the maximal open subset over which
	$g$ is \'etale.
	Since the finite \'etale covering
	$g^{-1}(U)\longrightarrow U$
	is locally trivial in the analytic topology,
	the restriction of $(\mathcal H,F_\bullet\mathcal H)$
	to $U$ is locally isomorphic to a direct sum of $d$
	copies of the filtered left $\mathcal D_U$-module
	underlying the constant Hodge module on $U$.
	As $F_0\mathcal O_U=\mathcal O_U$, it follows that
	\[
	(F_0\mathcal H)|_U=\mathcal H|_U.
	\]
	By the compatibility of the direct sum decomposition
	with the Hodge filtration, we obtain
	\begin{align*}
		A_a|_U=(F_0M_a)|_U=M_a|_U\ne 0,
		\qquad 0\leq a\leq t.
	\end{align*}
	The last inequality follows from \(\operatorname{Supp}M_a=Z\). Consequently, each \(A_a\) has positive rank.
	
	Since $M_0\cong\mathcal O_Z$ is coherent as an
	$\mathcal O_Z$-module, the corresponding polarizable
	complex Hodge module is smooth by
	\cite[Lemma~4.3]{PPS}.
	In other words, it is induced by a complex variation
	of Hodge structure on the whole of $Z$.
Hence its Hodge filtration is a filtration by
	vector subbundles. In particular, $M_0/F_0M_0$ is locally free.
	Since $(F_0M_0)|_U=M_0|_U$, this quotient has
	rank zero and hence vanishes.
	Consequently,
	\[
	A_0=F_0M_0=M_0\cong\mathcal O_Z.
	\]
	
(3) By the decomposition \eqref{trace decomp}, we have
\[
H^0(\widehat X,\mathcal O_{\widehat X})\cong H^0( Z,g_{*}\mathcal O_{\widehat X})\cong 
H^0(Z,\mathcal O_Z)\oplus H^0(Z,\pi^*E^\vee).
\]
Since $\widehat X$ and $Z$ are connected and projective, we have 
\begin{align}\label{vanish}
	H^0(Z,\pi^*E^\vee)=0.
\end{align}

By Grothendieck duality for the finite morphism $g$, we have $g_*\omega_{\widehat X}
\cong
(g_*\mathcal O_{\widehat X})^\vee\otimes\omega_Z.$ Substituting this isomorphism into \eqref{trace decomp} and \eqref{lowest piece} immediately gives
\begin{align*}
		F_0\mathcal H
		\cong g_*\omega_{\widehat X/Z}
		\cong (g_*\mathcal O_{\widehat X})^\vee
		\cong(\mathcal O_Z\oplus\pi^*E^\vee)^\vee
		\cong\mathcal O_Z\oplus\pi^*E.
	\end{align*}
Comparing this with \eqref{degree zero}, we get
	\[
	\mathcal O_Z\oplus\pi^*E\cong\mathcal O_Z\oplus\bigoplus_{a=1}^t A_a .
	\]
By \eqref{vanish}, the morphism from \(\pi^*E\) to \(\mathcal O_Z\) vanishes. Hence the above isomorphism implies the desired isomorphism \eqref{decomposition}. Substituting \eqref{decomposition} into \eqref{vanish}, we immediately obtain (3).
\end{proof}

\subsection{The ampleness of the Tschirnhausen bundle}\label{sec:descent-cover}

\begin{proof}[Proof of Theorem \ref{main}]
	Recall that $Y=G/P_k$ and that $\mathcal{O}_Y(1)$ is the ample
	generator of $\operatorname{Pic}(Y)$. Since $\mathcal{O}_Y(1)$ is very ample, it suffices to prove that
	$E(-1)$ is globally generated.
	Consider the natural projection
	$
	\pi\colon Z=G/B\longrightarrow Y$.
	Since $\pi_*\mathcal O_Z=\mathcal O_Y$, the projection
	formula gives
	\[
	H^0(Y,E(-1))
	\cong H^0(Z,\pi^*(E(-1))).
	\]
	As $\pi$ is surjective, it suffices to show that
	$\pi^*(E(-1))$ is globally generated.\\
	
	By \eqref{decomposition} and
	the fact that $\pi^*\mathcal{O}_Y(1)\cong L_{\lambda_k}$, we have
	\[
	\pi^*(E(-1))
	\cong
	\bigoplus_{a=1}^t
	\bigl(A_a\otimes L_{-\lambda_k}\bigr).
	\]
	We shall prove that each summand on the right is
	globally generated.
	By Lemma~\ref{lem:cover-hodge} and
	Proposition~\ref{prop:cover-decomposition},
	each $(M_a,F_\bullet M_a)$ satisfies the hypotheses
	of Proposition~\ref{positive}. By the first assertion of
	Proposition~\ref{positive}, each $A_a$
	is globally generated. Hence so is $\det A_a$. Write
	\[
	\det A_a\cong
	L_{\sum_{i\in\Delta}d_{a,i}\lambda_i}.
	\]
	Then $d_{a,i}\geq 0$ for all $1\le a\le t$ and $i\in\Delta$. 
On the other hand, since
	$\operatorname{Pic}(Y)=\mathbb Z[L_{\lambda_k}]$, we may write
	$\det E\cong L_{b\lambda_k}$ for some integer $b$.
	Taking determinants in \eqref{decomposition},
	we obtain
	\[
	\bigotimes_{a=1}^t\det A_a
	\cong\pi^*(\det E)
	\cong L_{b\lambda_k}.
	\]
Comparing the coefficients of the fundamental weights
and using the nonnegativity of the $d_{a,i}$, we deduce
that
\[
d_{a,i}=0
\qquad\text{for all }1\leq a\leq t
\text{ and }i\ne k.
\]

We claim that $d_{a,k}>0$ for every $a$.
Indeed, if $d_{a,k}=0$ for some $a$, then
$\det A_a\cong\mathcal O_Z$, and hence $c_1(A_a)=0$.
Since $Z$ is a smooth projective rationally connected
variety and $A_a$ is globally generated,
\cite[Lemma~3.1]{FLL} implies that $A_a$ is trivial.
This contradicts Proposition~\ref{prop:cover-decomposition} (3),
as $A_a$ has positive rank.
It now follows from the second assertion of
Proposition~\ref{positive} that
$A_a\otimes L_{-\lambda_k}$ is globally generated
for every $a$. Consequently, $\pi^*(E(-1))$ is
globally generated, which completes the proof.
\end{proof}

\section{Finite covers of rational homogeneous spaces of arbitrary Picard number}

In this section, we prove the conjecture of Kim and Manivel on the
$k$-ampleness of the Tschirnhausen bundles. We first recall some basic background and notions before stating the conjecture.

Let $Y=G/P_I$ be a positive dimensional rational
homogeneous space. For each $i\in I$, consider the
natural projection
\[
p_i\colon Y=G/P_I\longrightarrow G/P_i.
\]
Recall that $L_{\lambda_i}$ denotes both the ample
generator of $\operatorname{Pic}(G/P_i)$ and its
pullbacks to $Y$ and $Z=G/B$.
If a cover $f\colon X\to Y$ of degree $d\geq 2$
is obtained by base change from a finite flat cover
$f_i$ of $G/P_i$, then
$E_f\cong p_i^*E_{f_i}$ by flat base change.
Thus $E_f$ is trivial along the fibers of $p_i$ and
cannot be ample if these fibers have positive dimension.
This observation led Kim and Manivel \cite[Section 5.3]{KM}
to consider the bound
\begin{equation}\label{eq:kY}
	k_Y=\max_{i\in I}\dim(P_i/P_I).
\end{equation}

Recall that a vector bundle $V$ on $Y$ is
\emph{$k$-ample} in the sense of Sommese \cite{Som}
if, for some integer $m>0$, the line bundle
$\mathcal O_{\mathbb P_Y(V)}(m)$ is globally generated
and the morphism defined by its complete linear system
has fibers of dimension at most $k$.

If $V$ is globally generated, then $V$ is $k$-ample
if and only if every irreducible closed subvariety
$S\subseteq Y$ admitting a quotient
$V|_S\twoheadrightarrow\mathcal O_S$
has dimension at most $k$
(see \cite[p.~109]{Kim1}).

\begin{conjecture}[Kim--Manivel
	{\normalfont\cite[Section 5.3]{KM}}]
	\label{conj:kim-manivel}
	Let $f:X\to Y=G/P_I$ be a branched covering, with $X$ smooth and connected. Then the Tschirnhausen bundle
	$E_f$ is $k_Y$-ample.
\end{conjecture}

Kim and Manivel proved that $E_f$ is globally generated
when $G=\mathrm{SL}_n(\mathbb C)$ or
$\mathrm{Sp}_{2n}(\mathbb C)$
\cite[Theorem~D]{KM}.
We prove the following stronger statement for
arbitrary $Y=G/P_I$.

\begin{theorem}\label{thm:mixed-evaluation}\label{partial}
	Let $f\colon X\to Y=G/P_I$ be as in
	Conjecture~\ref{conj:kim-manivel}.
Then the natural evaluation map
	\begin{equation}\label{eq:mixed-evaluation}
		\bigoplus_{i\in I}H^0(Y,E\otimes L_{-\lambda_i})\otimes_{\mathbb C}L_{\lambda_i}
		\longrightarrow E_f
	\end{equation}
	is surjective. In particular, $E_f$ is $k_Y$-ample.
\end{theorem}

\begin{proof}
		Set $E=E_f$.
To prove the surjectivity of \eqref{eq:mixed-evaluation},
	it suffices to prove it after pullback by the natural
	projection $\pi\colon Z=G/B\to Y=G/P_I$. Similarly to the proof of Theorem \ref{main}, we obtain from
	 Lemma~\ref{lem:cover-hodge} and
	Proposition~\ref{prop:cover-decomposition} that
	\[
	\pi^*E\cong\bigoplus_{a=1}^t A_a,
	\]
	where $A_a=F_0M_a$ and $H^0(Z,A_a^\vee)=0$ for every $a$.
	Each $(M_a,F_\bullet M_a)$ satisfies the hypotheses
	of Proposition~\ref{positive}.
	Since $\pi_*\mathcal O_Z=\mathcal O_Y$, the projection
	formula gives
	\[
		H^0(Y,E\otimes L_{-\lambda_i})
		\cong H^0(Z,\pi^*E\otimes L_{-\lambda_i})
		\cong\bigoplus_{a=1}^t
		H^0(Z,A_a\otimes L_{-\lambda_i}).\]
	Under these identifications, the pullback of
	\eqref{eq:mixed-evaluation} is the direct sum
	over $a$ of the maps
	\begin{equation}\label{eq:summand-evaluation}
		\bigoplus_{i\in I}
		H^0(Z,A_a\otimes L_{-\lambda_i})
		\otimes_{\mathbb C}L_{\lambda_i}
		\longrightarrow A_a.
	\end{equation}
	It therefore suffices to find, for each $a$, an index
	$i(a)\in I$ such that $A_a\otimes L_{-\lambda_{i(a)}}$ is
	globally generated.
	
	Write
	\[
	\det A_a\cong L_{\sum_{j\in\Delta}d_{a,j}\lambda_j}.
	\]
	By Proposition~\ref{positive}, each $A_a$ is globally
	generated. Thus $d_{a,j}\geq 0$ for all $a$ and $j$.
	Since $\operatorname{Pic}(Y)$ is generated by the
	$L_{\lambda_i}$ with $i\in I$, comparing coefficients in
	$\bigotimes_a\det A_a\cong\pi^*(\det E)$ gives
	%\[\sum_{a=1}^t d_{a,j}=0\qquad (j\notin I).\]
	 $d_{a,j}=0$ for every $a$ and every $j\notin I$.
	As in the proof of Theorem~\ref{main}, the vanishing
	of $H^0(Z,A_a^\vee)$ rules out
	$\det A_a\cong\mathcal O_Z$. Therefore for each $a$, we may choose $i(a)\in I$
	with $d_{a,i(a)}>0$.
	By Proposition~\ref{positive},
	$A_a\otimes L_{-\lambda_{i(a)}}$ is globally generated.
	Thus the $i(a)$-th summand alone surjects onto $A_a$
	in \eqref{eq:summand-evaluation}, proving the
	surjectivity of \eqref{eq:mixed-evaluation}.\\
	
	Since each $L_{\lambda_i}$ is globally generated,
	so is $E$.
	To prove the $k_Y$-ampleness of $E$, let $S\subseteq Y$ be an
	irreducible closed subvariety admitting a quotient
	$E|_S\twoheadrightarrow\mathcal O_S$.
	Restricting \eqref{eq:mixed-evaluation} to $S$ and
	composing with this quotient gives a surjection
	\[
	\bigoplus_{i\in I}
	H^0(Y,E\otimes L_{-\lambda_i})\otimes_{\mathbb C}L_{\lambda_i}|_S
	\twoheadrightarrow\mathcal O_S.
	\]
	The source is a direct sum of copies of the line
	bundles $L_{\lambda_i}|_S$, so at least one of these
	copies maps nontrivially to $\mathcal O_S$.
	Since $L_{\lambda_i}|_S$ is globally generated,
	this map sends some global section to a nonzero
	constant and is therefore an isomorphism.
	As $L_{\lambda_i}$ is pulled back from an ample
	line bundle on $G/P_i$, the image $p_i(S)$ is a point.
	Consequently,
	\[
	\dim S\leq\dim(P_i/P_I)\leq k_Y.
	\]
	This proves that $E$ is
	$k_Y$-ample.
\end{proof}

\begin{remark}
	When $I=\{k\}$, tensoring \eqref{eq:mixed-evaluation} with $\mathcal{O}_Y(-1)$
	gives the evaluation map of $E(-1)$,
	recovering Theorem~\ref{main}.
\end{remark}

Combining Theorem~\ref{thm:mixed-evaluation} with
Kim's extension \cite[Theorem~(4.2)]{Kim1} of
Lazarsfeld's theorem \cite[Theorem~2.1]{Laz}
gives the following Barth-Lefschetz-Lazarsfeld type theorem.

\begin{corollary}\label{cor:barth-arbitrary}
	Let $f\colon X\to Y=G/P_I$ be as in
	Theorem~\ref{thm:mixed-evaluation},
	and let $n=\dim Y$ and $d=\deg f$.
	Then for every integer \(r\) with
	$0\le r\le n-d-k_Y+1$,
	the pullback map
	\[
	f^*\colon H^r(Y,\mathbb C)\longrightarrow H^r(X,\mathbb C)
	\]
	is an isomorphism.
\end{corollary}

\section*{AI declaration} The authors proposed the research questions and ideas of this paper.
This work was partially assisted by AI. AI tools also assisted with English editing and
checking the exposition. The authors are responsible for the final mathematical content.

\iffalse

\fi

\bibliography{ref}
\bibliographystyle{plain}
\end{document}